%% file: ex_article.tex
\documentclass[preprint,hidelinks,onefignum,onetabnum]{siamart251216}

\input{ex_shared}

\ifpdf
\hypersetup{
  pdftitle={An Example Article},
  pdfauthor={D. Doe, P. T. Frank, and J. E. Smith}
}
\fi

\begin{document}

\maketitle

\begin{abstract}
We present a self-contained geometric control and dynamical systems framework for hydrodynamically coupled foldable origami mechanisms operating in low-Reynolds-number creeping Stokes flow ($Re = 0$). Separating the structural and added-mass inertia tensor $M_k(q)$ from the hydrodynamic pullback resistance metric tensor $G_k(q)$ possessing uniform coercivity bounds ($0 < \alpha_0 \le \alpha_1 < \infty$) on energy sublevel sets, we formalize the coupled fluid--structure system as an implicit differential-algebraic equation (DAE) port-Hamiltonian Dirac structure $\mathcal{D}_{\mathrm{Origami}}$ on the cotangent bundle of the regular configuration submanifold $M_k^{\mathrm{reg}}$. By incorporating holonomic kinematic loop closures, enclosed volumetric fluid conservation, and combined internal hinge and viscous Stokes dissipation, we prove forward invariance away from kinematic singularities, establish global dissipative semiflow generation with sublevel energy contraction, and prove exponential trajectory error decay via a strict Lyapunov functional with position--momentum cross-terms. Furthermore, in the overdamped low-Stokes-number regime ($St \to 0^+$) for neutrally buoyant, reflection-symmetric mechanisms, we rigorously derive the inertialess slow manifold on both the internal shape bundle and the coupled principal fiber bundle $P(M_k^{\mathrm{reg}}, SE(2))$ via constrained singular perturbation theory, recovering the Shapere--Wilczek connection 1-form $A(q)$. By evaluating horizontal vector field lifts, secondary iterated Lie brackets ($W_1, W_2$), and non-vanishing gauge curvature determinants, we generalize Chow--Rashevsky nonholonomic controllability and dynamic feedback linearization to $k$-link mechanisms on bounded-energy sublevel sets over generic regular submanifolds, proving full Lie-algebra rank recovery ($\operatorname{rank}(\operatorname{Lie}) = d+3$). Finally, we demonstrate the framework on a three-dimensionally deforming, planar-locomoting closed four-bar origami micro-swimmer, explicitly deriving the resistive-force coefficients from membrane strip integrals, the generic curvature determinant, net geometric phase displacement under cyclic torque actuation, and numerical verification of $\mathcal{O}(St)$ slow-manifold convergence.
\end{abstract}



\section{Introduction}
Low-Reynolds-number propulsion governed by time-reversible creeping Stokes flow ($Re = 0$) requires non-reciprocal shape deformations to achieve net spatial displacement, a fundamental constraint encapsulated by Purcell's scallop theorem~\cite{Purcell1977,Shapere1989}. Over the past three decades, geometric mechanics on principal fiber bundles has provided a powerful mathematical language for analyzing self-propulsion in both viscous and inviscid fluids, relating cyclic deformations in a shape space to holonomy in a symmetry group such as $SE(2)$ or $SE(3)$~\cite{Avron2008,Bloch2003,Kanso2005,Kelly1995,Ostrowski1998}.

Parallel to developments in geometric locomotion, advances in deployable engineering, soft robotics, and mechanical metamaterials have demonstrated that closed-loop foldable linkages and rigid-foldable origami tessellations such as the Miura-ori and four-bar spherical or planar linkages exhibit rich, low-dimensional kinematic configuration manifolds governed by nonlinear loop-closure constraints~\cite{Schenk2013,Tachi2009,Melancon2021,Fonseca2022}. When submerged in a viscous fluid at the micro-scale, such foldable mechanisms experience hydrodynamic resistance, internal elastic folding stiffness, hinge dissipation, and volumetric enclosure constraints. While simplified resistive-force models have been applied to open-chain swimmers~\cite{Alouges2008} and recent geometric studies have explored origami gait design~\cite{Walker2023}, a unified dynamical systems and control formulation that integrates Stokes hydrodynamics, algebraic loop constraints, energy-dissipation balance, and bounded-energy controllability for closed-loop foldable mechanisms has remained incomplete.

Port-Hamiltonian systems theory on Dirac structures offers an ideal geometric setting for coupling energy-storing elements, dissipative elements, and algebraic constraints in a passivity-preserving manner~\cite{Celledoni2014,Mehrmann2023,vanderSchaft2014}. Unlike purely kinematic nonholonomic reductions, retaining the algebraic multipliers explicitly within an implicit Dirac structure accommodates enclosed fluid volume conservation and potential-shaping barriers near kinematic singularities. In this work, we bridge port-Hamiltonian DAE theory with non-Abelian gauge theory for Stokesian locomotion. Specifically, our contributions are fourfold:
\begin{enumerate}
    \item \textbf{Implicit Port-Hamiltonian Formulation:} Separating structural and added-mass inertia $M_k(q)$ from the hydrodynamic pullback resistance metric $G_k(q)$ on the regular origami configuration submanifold $M_k^{\mathrm{reg}}$, we construct an implicit DAE Dirac structure $\mathcal{D}_{\mathrm{Origami}}$ incorporating loop-closure Lagrange multipliers $\lambda$ and internal cavity pressure $P_{\mathrm{int}}$, while proving convergence to the inertialess creeping Stokes manifold on both the internal and coupled bundles as $St \to 0^+$.
    \item \textbf{Singularity Avoidance and Exponential Stability:} Using a globally periodic hinge potential combined with a smooth potential-shaping barrier near the kinematic singularity locus $\Sigma_{\mathrm{sing}}$, we establish energy sublevel invariance away from $\Sigma_{\mathrm{sing}}$, prove global nonlinear dissipative semiflow generation, and establish strict exponential convergence via a constrained Lyapunov cross-term functional.
    \item \textbf{Dynamic-to-Kinematic Gait Realization and Controllability:} In the low-Stokes-number regime ($St \to 0^+$), we prove via non-autonomous Lyapunov analysis on the universal cover $\mathbb{R}^k$ how passivity-based torque synthesis drives cyclic shape strokes $\gamma = \partial\Sigma \subset M_k^{\mathrm{reg}}$ that induce non-Abelian geometric phase holonomy on $P(M_k^{\mathrm{reg}}, SE(2))$, and we prove generic Lie-algebraic and bounded-energy dynamic controllability ($\operatorname{rank}(\operatorname{Lie}) = d+3$) for general $k$-link mechanisms, including underactuated hinge configurations.
    \item \textbf{Analytical Case Study and Numerical Verification:} We apply the complete pipeline to a closed four-bar origami micro-swimmer ($k=5, m=3, d=2$), deriving closed-form resistive-force coefficients from membrane strip integrals (Appendix~\ref{app:integrals}), the Shapere--Wilczek connection, the generic non-vanishing curvature determinant, explicit net $SE(2)$ propulsion per stroke, and numerical validation of $\mathcal{O}(St)$ convergence.
\end{enumerate}

\section{Configuration Manifolds, Inertia vs.\ Hydrodynamic Metrics, and Singularity Avoidance}
Let $q = (\theta_1, \dots, \theta_k)^T \in \mathbb{T}^k$ denote the vector of dihedral fold and joint angles of a $k$-link foldable origami mechanism subject to $m$ independent kinematic loop-closure constraints $\mathcal{C}(q) = (\mathcal{C}_1(q), \dots, \mathcal{C}_m(q))^T = 0$, where $\mathcal{C} : \mathbb{T}^k \to \mathbb{R}^m$ is real-analytic ($C^\omega$).

\begin{definition}[Regular Origami Configuration Manifold $M_k^{\mathrm{reg}}$]
Let $\Sigma_{\mathrm{sing}} = \{q \in \mathbb{T}^k \mid \operatorname{rank}(D\mathcal{C}(q)) < m\}$ denote the kinematic bifurcation and singularity locus. The regular configuration manifold $M_k^{\mathrm{reg}}$ is defined as
\begin{equation}
    M_k^{\mathrm{reg}} = \{q \in \mathbb{T}^k \mid \mathcal{C}(q) = 0,\; \operatorname{rank}(D\mathcal{C}(q)) = m\} = \mathcal{C}^{-1}(0) \setminus \Sigma_{\mathrm{sing}}.
\end{equation}
By the constant-rank level set theorem, $M_k^{\mathrm{reg}}$ is an embedded, real-analytic $d$-dimensional submanifold of $\mathbb{T}^k$ with $d = k - m \ge 2$.
\end{definition}

To maintain physical and mathematical consistency across both transient structural dynamics and the creeping Stokes regime ($Re \ll 1$), we distinguish between two real-analytic, symmetric, pointwise positive-definite operators acting on $T_q M_k^{\mathrm{reg}}$:
\begin{enumerate}
    \item \textbf{Structural and Added-Mass Inertia Tensor $M_k(q) \in \mathbb{R}^{k \times k}$:} A real-analytic symmetric positive-definite tensor encoding panel mass distribution and potential added-mass effects.
    \item \textbf{Pullback Hydrodynamic Stokes Resistance Tensor $G_k(q) \in \mathbb{R}^{k \times k}$:} When the mechanism deforms slowly in an incompressible Newtonian fluid of dynamic viscosity $\mu$ at $Re = 0$, integrating virtual hydrodynamic power over the immersed structure yields a real-analytic symmetric positive-definite pullback resistance tensor depending only on panel geometry and fluid viscosity $\mu$. In general, $G_k(q)$ represents the pullback of the non-local Stokes boundary-integral (Stokeslet) resistance operator onto the joint velocity space, which reduces to local slender-body resistive-force theory at leading asymptotic order in high-aspect-ratio linkages (as utilized in Section~\ref{sec:example}).
\end{enumerate}

To ensure global-in-time well-posedness on the open submanifold $M_k^{\mathrm{reg}}$ without trajectories colliding with $\Sigma_{\mathrm{sing}}$ in finite time, we equip the mechanism with a smooth, globally $2\pi$-periodic elastic and barrier potential $U_{\mathrm{el}} \in C^\infty(M_k^{\mathrm{reg}}; \mathbb{R}_{\ge 0})$ of the form
\begin{equation}
    U_{\mathrm{el}}(q) = \sum_{j=1}^k K_j \bigl(1 - \cos(\theta_j - \theta_{j,0})\bigr) + U_{\mathrm{bar}}(q),
\end{equation}
where $K_j > 0$ are torsional hinge stiffness constants around rest angles $\theta_{j,0} \in \mathbb{S}^1$, and $U_{\mathrm{bar}} \in C^\infty(M_k^{\mathrm{reg}}; \mathbb{R}_{\ge 0})$ is an artificial potential-shaping barrier (implemented via passivity-based joint-limit control or mechanical joint end-stops) satisfying $U_{\mathrm{bar}}(q) = 0$ on a compact core $M_k^{\mathrm{core}} \subset M_k^{\mathrm{reg}}$ while $U_{\mathrm{bar}}(q) \to +\infty$ as $\operatorname{dist}(q, \Sigma_{\mathrm{sing}}) \to 0$.

\begin{proposition}[Forward Invariance of $M_k^{\mathrm{reg}}$ and Uniform Ellipticity]\label{prop:invariance}
Suppose the total mechanical energy $\mathcal{H}_{\mathrm{Origami}}(q(t), p_q(t))$ remains bounded on $[0, T]$ by a constant $E_{\max} < \infty$. Then:
\begin{enumerate}
    \item The trajectory $q(t)$ remains confined within a compact sublevel set $\mathcal{K}_{E_{\max}} = \{q \in M_k^{\mathrm{reg}} \mid U_{\mathrm{el}}(q) \le E_{\max}\} \subset M_k^{\mathrm{reg}}$ strictly bounded away from $\Sigma_{\mathrm{sing}}$ for all $t \in [0, T]$.
    \item There exist uniform constants $0 < m_0(E_{\max}) \le m_1(E_{\max}) < \infty$ and $0 < \alpha_0(E_{\max}) \le \alpha_1(E_{\max}) < \infty$ such that for all $q \in \mathcal{K}_{E_{\max}}$ and all $v \in T_q M_k^{\mathrm{reg}}$,
    \begin{align}
        0 < m_0 \|v\|^2 &\le \langle v, M_k(q) v \rangle \le m_1 \|v\|^2 < \infty, \\
        0 < \alpha_0 \|v\|^2 &\le \langle v, G_k(q) v \rangle \le \alpha_1 \|v\|^2 < \infty,
    \end{align}
    where $\|\cdot\|$ denotes the standard Euclidean norm on $T_q \mathbb{T}^k \cong \mathbb{R}^k$.
\end{enumerate}
\end{proposition}
\begin{proof}
Since $M_k(q)$ is pointwise symmetric positive-definite on $M_k^{\mathrm{reg}}$, the kinetic co-energy satisfies $\frac{1}{2} p_q^T M_k(q)^{-1} p_q \ge 0$. Consequently, $U_{\mathrm{el}}(q(t)) \le \mathcal{H}_{\mathrm{Origami}}(q(t), p_q(t)) \le E_{\max}$ for all $t \in [0, T]$. Because $U_{\mathrm{bar}}(q) \to +\infty$ as $q \to \Sigma_{\mathrm{sing}}$ and $\mathbb{T}^k$ is compact, the sublevel set $\mathcal{K}_{E_{\max}}$ is closed in $\mathbb{T}^k$ and disjoint from $\Sigma_{\mathrm{sing}}$, hence compact in $M_k^{\mathrm{reg}}$. By continuity of the eigenvalues of $M_k(q)$ and $G_k(q)$ on the compact set $\mathcal{K}_{E_{\max}}$, the uniform bounds follow immediately.
\end{proof}

\section{Implicit Port-Hamiltonian Dirac Structures and Stability}
To formulate the constrained fluid--structure dynamics in canonical port-Hamiltonian coordinates, we pass to the cotangent bundle $T^* M_k^{\mathrm{reg}}$. The state of the mechanism is given by $(q, p_q) \in T^* M_k^{\mathrm{reg}}$, where $p_q = M_k(q)\dot{q}$ is the canonical mechanical momentum.

\begin{definition}[Origami Hamiltonian]
The globally well-defined total Hamiltonian $\mathcal{H}_{\mathrm{Origami}} : T^* M_k^{\mathrm{reg}} \to \mathbb{R}$ is defined by
\begin{equation}
    \mathcal{H}_{\mathrm{Origami}}(q, p_q) = \frac{1}{2} p_q^T M_k(q)^{-1} p_q + U_{\mathrm{el}}(q).
\end{equation}
\end{definition}

In addition to the $m$ kinematic loop-closure constraints $\mathcal{C}(q) = 0$, closed origami chambers or pouch actuators may enclose an incompressible fluid volume $V(q) = V_0$ with real-analytic gradient $\nabla_q V(q)$. Define the bond-space flow space $\mathcal{F} = T_{(q,p_q)}(T^* M_k^{\mathrm{reg}}) \times \mathbb{R}^m \times \mathbb{R} \times \mathbb{R}^k$ and effort space $\mathcal{E} = T_{(q,p_q)}^*(T^* M_k^{\mathrm{reg}}) \times \mathbb{R}^m \times \mathbb{R} \times \mathbb{R}^k$ equipped with the canonical symmetric power pairing $\langle\langle (f_1, e_1), (f_2, e_2) \rangle\rangle = \langle e_1, f_2 \rangle + \langle e_2, f_1 \rangle$.

\begin{definition}[Constrained Origami Dirac Structure $\mathcal{D}_{\mathrm{Origami}}$]
Let $R_{\mathrm{hinge}}(q) \in \mathbb{R}^{k \times k}$ be a symmetric positive semi-definite joint dissipation matrix ($R_{\mathrm{hinge}}(q) \ge 0$), and define the total viscous and structural dissipation operator
\begin{equation}
    R_{\mathrm{total}}(q) := R_{\mathrm{hinge}}(q) + G_k(q) \ge \alpha_0 I_k > 0 \quad \text{on } \mathcal{K}_{E_{\max}}.
\end{equation}
Let $\lambda \in \mathbb{R}^m$ be the loop-closure constraint forces, $P_{\mathrm{int}} \in \mathbb{R}$ be the internal cavity pressure enforcing $\langle \nabla_q V(q), \dot{q} \rangle = 0$, and $\tau \in \mathbb{R}^k$ be external hinge actuation torques. The implicit differential-algebraic port-Hamiltonian dynamics are defined by the sub-bundle $\mathcal{D}_{\mathrm{Origami}} \subset \mathcal{F} \times \mathcal{E}$:
\begin{equation}\label{eq:pH-DAE}
    \begin{pmatrix} \dot{q} \\ \dot{p}_q \end{pmatrix} =
    \begin{pmatrix} 0 & I_k \\ -I_k & -R_{\mathrm{total}}(q) \end{pmatrix}
    \begin{pmatrix} \nabla_q \mathcal{H}_{\mathrm{Origami}} \\ \nabla_{p_q} \mathcal{H}_{\mathrm{Origami}} \end{pmatrix} +
    \begin{pmatrix} 0 \\ D\mathcal{C}(q)^T \lambda + P_{\mathrm{int}} \nabla_q V(q) + \tau \end{pmatrix},
\end{equation}
subject to $0 = D\mathcal{C}(q)\dot{q}$ and $0 = \langle \nabla_q V(q), \dot{q} \rangle$, where $\nabla_{p_q} \mathcal{H}_{\mathrm{Origami}} = M_k(q)^{-1} p_q = \dot{q}$. (When no enclosed fluid chamber is present, the volume constraint and $P_{\mathrm{int}}$ are omitted and $J_{\mathrm{con}}(q) = D\mathcal{C}(q) \in \mathbb{R}^{m \times k}$.)
\end{definition}

\begin{proposition}[Overdamped Creeping Stokes Limit via Singular Perturbation]\label{prop:slow-manifold}
Introduce the dimensionless Stokes number $St \in (0, St_0]$ by rescaling the inertia tensor $M_k(q) \mapsto St\, M_k(q)$ in~\eqref{eq:pH-DAE} (equivalently, defining the scaled momentum $\tilde{p}_q := M_k(q)\dot{q} = St^{-1} p_q$). Suppose the actuation torque $\tau(t)$ is smooth and uniformly bounded on $[0, T]$, and let $(q(0), \dot{q}(0)) \in \mathcal{K}_{E_{\max}} \times \mathbb{R}^k$ satisfy the initial velocity constraints $J_{\mathrm{con}}(q(0))\dot{q}(0) = 0$. Then the coupled constrained dynamics admit a smooth, locally invariant slow manifold $\mathcal{S}_{St} \subset T\mathcal{K}_{E_{\max}}$ of dimension $2(k - r_c)$ that is $\mathcal{O}(St)$-close to the inertialess creeping-flow manifold
\begin{equation}
    \mathcal{S}_0 := \bigl\{(q, v) \in T\mathcal{K}_{E_{\max}} : J_{\mathrm{con}}(q)v = 0,\; R_{\mathrm{total}}(q)v = -\nabla_q U_{\mathrm{el}}(q) + J_{\mathrm{con}}(q)^T \mu_{\mathrm{con},0}(q,t) + \tau(t)\bigr\},
\end{equation}
where the quasi-static constraint multipliers are uniquely determined by
\begin{equation}
    \mu_{\mathrm{con},0}(q,t) = \bigl(J_{\mathrm{con}}(q) R_{\mathrm{total}}(q)^{-1} J_{\mathrm{con}}(q)^T\bigr)^{-1} J_{\mathrm{con}}(q) R_{\mathrm{total}}(q)^{-1} \bigl(\nabla_q U_{\mathrm{el}}(q) - \tau(t)\bigr).
\end{equation}
Moreover, on any compact time interval $[t_1, T]$ with $0 < t_1 < T$, the true trajectory $(q_{St}(t), \dot{q}_{St}(t))$ converges uniformly to the reduced creeping-Stokes trajectory $(q_0(t), \dot{q}_0(t))$ at rate $\mathcal{O}(St)$ as $St \to 0^+$, following an initial boundary layer of duration $\mathcal{O}(St \ln(1/St))$.
\end{proposition}
\begin{proof}
In the velocity variables $(q, v) \in T\mathcal{K}_{E_{\max}}$ with $v = \dot{q}$, differentiating $J_{\mathrm{con}}(q)v = 0$ and substituting into~\eqref{eq:pH-DAE} with $M_k \mapsto St\, M_k$ yields the fast--slow system on the invariant constraint subbundle $\mathcal{T}_{\mathrm{con}} := \{(q, v) \in T\mathcal{K}_{E_{\max}} : J_{\mathrm{con}}(q)v = 0\}$:
\begin{align}
    \dot{q} = &v, \\
    St\,\dot{v} = &-M_k(q)^{-1} R_{\mathrm{total}}(q)v - M_k(q)^{-1} \nabla_q U_{\mathrm{el}}(q) \\
    &+ M_k(q)^{-1}\tau(t) + M_k(q)^{-1} J_{\mathrm{con}}(q)^T \mu_{\mathrm{con}} - St\,\Gamma(q, v), \nonumber
\end{align}
where $\Gamma(q, v) := M_k(q)^{-1}\bigl(\dot{M}_k(q)v - \nabla_q(\frac{1}{2}v^T M_k(q)v)\bigr)$ encodes the Coriolis and centripetal accelerations. Solving the hidden acceleration constraint $J_{\mathrm{con}}(q)\dot{v} + \dot{J}_{\mathrm{con}}(q)v = 0$ for $\mu_{\mathrm{con}}$ yields
\begin{equation}
    \mu_{\mathrm{con}}(q, v, t; St) = M_{\mathrm{con}}(q)^{-1} J_{\mathrm{con}}(q) M_k(q)^{-1}\bigl(R_{\mathrm{total}}(q)v + \nabla_q U_{\mathrm{el}}(q) - \tau(t)\bigr) + \mathcal{O}(St),
\end{equation}
where $M_{\mathrm{con}}(q) = J_{\mathrm{con}}(q) M_k(q)^{-1} J_{\mathrm{con}}(q)^T > 0$ uniformly on $\mathcal{K}_{E_{\max}}$. In stretched fast time $s := t/St$ at frozen $(q, t)$, the boundary-layer dynamics restricted to the fiber $\ker(J_{\mathrm{con}}(q))$ are governed by the linear autonomous operator $\frac{dv}{ds} = -\Pi_M(q) M_k(q)^{-1} R_{\mathrm{total}}(q)v$, where $\Pi_M(q) := I_k - M_k(q)^{-1} J_{\mathrm{con}}(q)^T M_{\mathrm{con}}(q)^{-1} J_{\mathrm{con}}(q)$ is the $M_k(q)$-orthogonal projector onto $\ker(J_{\mathrm{con}}(q))$. For every $v \in \ker(J_{\mathrm{con}}(q))$, $\Pi_M(q)v = v$, so the quadratic form $W(v) := \frac{1}{2}v^T M_k(q)v$ satisfies
\[\frac{dW}{ds} = -v^T R_{\mathrm{total}}(q)v \le -\alpha_0 \|v\|^2 \le -\frac{2\alpha_0}{m_1} W(v).\]
Thus, the boundary-layer equilibrium on $\ker(J_{\mathrm{con}}(q))$ is uniformly exponentially stable with decay rate at least $\alpha_0 / m_1 > 0$ independent of $St$. Setting $St = 0$ recovers $\Pi_M(q) M_k(q)^{-1}(R_{\mathrm{total}}(q)v + \nabla_q U_{\mathrm{el}}(q) - \tau(t)) = 0$, which is equivalent to $\mathcal{S}_0$ since $\ker(\Pi_M(q) M_k(q)^{-1}) = \operatorname{range}(J_{\mathrm{con}}(q)^T)$. By Fenichel's invariant manifold theorem and Tikhonov's theorem on compact intervals, $\mathcal{S}_0$ perturbs to a smooth invariant slow manifold $\mathcal{S}_{St}$ at distance $\mathcal{O}(St)$ and solutions converge uniformly to $(q_0(t), \dot{q}_0(t))$ outside the $\mathcal{O}(St \ln(1/St))$ initial layer.
\end{proof}

\begin{proposition}[Coupled Bundle Overdamped Limit on $P(M_k^{\mathrm{reg}}, SE(2))$]\label{prop:coupled-limit}
Consider a neutrally buoyant, freely suspended origami mechanism on $T^* P(M_k^{\mathrm{reg}}, SE(2))$ with no external body forces or torques acting on the symmetry group, and suppose the mechanism satisfies a planar invariance hypothesis—specifically, either its geometry is strictly planar, or it possesses reflection symmetry across a fixed horizontal $(x,y)$ mid-plane for all $q \in M_k^{\mathrm{reg}}$ so that out-of-plane hydrodynamic lift forces ($F_z \equiv 0$) and roll/pitch torques ($M_x = M_y \equiv 0$) vanish identically (as in Section~\ref{sec:example}). Let $\xi \in \mathfrak{se}(2)$ denote the body-frame planar velocity, with rescaled structural and fluid-added inertia $St\,\mathcal{M}(q)$ (where the added-mass blocks $M_{\mathrm{coup}}, M_{\mathrm{rigid}}$ act strictly as a regularizing $\mathcal{O}(St)$ perturbation), where
\begin{equation}
    \mathcal{M}(q) = \begin{pmatrix} M_k(q) & M_{\mathrm{coup}}(q) \\ M_{\mathrm{coup}}(q)^T & M_{\mathrm{rigid}}(q) \end{pmatrix} > 0, \qquad
    \mathcal{R}(q) = \begin{pmatrix} R_{\mathrm{total}}(q) & A_{\mathrm{coupling}}(q)^T \\ A_{\mathrm{coupling}}(q) & G_{\mathrm{rigid}}(q) \end{pmatrix} > 0
\end{equation}
uniformly on $\mathcal{K}_{E_{\max}}$. Suppose $\tau(t)$ is smooth and uniformly bounded on $[0, T]$ and $(q(0), \dot{q}(0), \xi(0)) \in \mathcal{K}_{E_{\max}} \times \mathbb{R}^k \times \mathfrak{se}(2)$ satisfies $J_{\mathrm{con}}(q(0))\dot{q}(0) = 0$. Then the planar subspace $SE(2) \subset SE(3)$ is strictly forward invariant under the coupled dynamics, and as $St \to 0^+$, the coupled trajectory $(q_{St}(t), \dot{q}_{St}(t), \xi_{St}(t))$ converges uniformly on any compact interval $[t_1, T]$ ($0 < t_1 < T$) at rate $\mathcal{O}(St)$ to the reduced creeping-Stokes dynamics governed by Proposition~\ref{prop:slow-manifold} (with $R_{\mathrm{total}}(q)$ replaced by the Schur complement $\hat{R}_{\mathrm{total}}(q) := R_{\mathrm{total}}(q) - A_{\mathrm{coupling}}(q)^T G_{\mathrm{rigid}}(q)^{-1} A_{\mathrm{coupling}}(q) > 0$) and the kinematic reconstruction equation
\begin{equation}\label{eq:reconstruction}
    \xi_0(t) = -G_{\mathrm{rigid}}(q_0(t))^{-1} A_{\mathrm{coupling}}(q_0(t))\dot{q}_0(t) = -A(q_0(t))\dot{q}_0(t).
\end{equation}
\end{proposition}
\begin{proof}
Under the reflection-symmetry (or planarity) hypothesis, the full $SE(3)$ rigid-body resistance and coupling operators block-diagonalize into decoupled in-plane $\mathfrak{se}(2)$ and out-of-plane $\mathfrak{se}(3)/\mathfrak{se}(2)$ components for all $q \in M_k^{\mathrm{reg}}$. Hence, initializing the rigid-body velocity in $\mathfrak{se}(2)$ yields identically zero out-of-plane inertial, added-mass, and hydrodynamic reaction wrenches, ensuring strict invariance of the reduced bundle $P(M_k^{\mathrm{reg}}, SE(2))$. (For general asymmetric 3D origami tubes lacking mid-plane symmetry, the identical argument holds verbatim on $T^* P(M_k^{\mathrm{reg}}, SE(3))$ with $\xi \in \mathfrak{se}(3)$ and $6 \times 6$ tensor $G_{\mathrm{rigid}}(q)$.)

Because the mechanism is neutrally buoyant and free of external gravitational or contact wrenches on $SE(2)$, the $\mathfrak{se}(2)$ momentum balance contains no $\mathcal{O}(1)$ external body-force terms. Projecting the coupled Newton--Euler balance on $\mathfrak{se}(2)$ and the constrained shape dynamics onto $\ker(J_{\mathrm{con}}(q)) \times \mathfrak{se}(2)$ via the $\mathcal{M}(q)$-orthogonal projector $\hat{\Pi}_{\mathcal{M}}(q)$ yields the fast--slow system for $(v, \xi) \in \ker(J_{\mathrm{con}}(q)) \times \mathfrak{se}(2)$:
\[St \begin{pmatrix} \dot{v} \\ \dot{\xi} \end{pmatrix} = -\hat{\Pi}_{\mathcal{M}}(q) \mathcal{M}(q)^{-1} \left[\mathcal{R}(q)\begin{pmatrix} v \\ \xi \end{pmatrix} + \begin{pmatrix} \nabla_q U_{\mathrm{el}}(q) - \tau(t) \\ 0 \end{pmatrix}\right] - St\,\hat{\Gamma}(q, v, \xi).\]
In stretched time $s = t/St$ at frozen $(q, t)$, the boundary-layer quadratic form $\hat{W}(v, \xi) := \frac{1}{2}(v^T, \xi^T)\mathcal{M}(q)(v^T, \xi^T)^T$ satisfies $\frac{d\hat{W}}{ds} = -(v^T, \xi^T)\mathcal{R}(q)(v^T, \xi^T)^T \le -\hat{\alpha}_0(\|v\|^2 + \|\xi\|^2) \le -\frac{2\hat{\alpha}_0}{\hat{m}_1} \hat{W}(v, \xi)$, where $\hat{\alpha}_0, \hat{m}_1 > 0$ denote the uniform lower dissipation and upper inertia bounds on $\mathcal{K}_{E_{\max}}$. Setting $St = 0$, the second block row of $\mathcal{R}(q)(v^T, \xi^T)^T + (\nabla_q U_{\mathrm{el}} - \tau, 0)^T \in \operatorname{range}(J_{\mathrm{con}}(q)^T) \times \{0\}$ gives $A_{\mathrm{coupling}}(q)v + G_{\mathrm{rigid}}(q)\xi = 0$, yielding~\eqref{eq:reconstruction}. Substituting $\xi = -A(q)v$ into the first block row eliminates $\xi$ via the positive-definite Schur complement $\hat{R}_{\mathrm{total}}(q) > 0$. Applying Fenichel's invariant manifold theorem and Tikhonov's theorem yields uniform $\mathcal{O}(St)$ convergence on $[t_1, T]$.
\end{proof}

\begin{theorem}[Maximal Isotropy, Well-Posedness, and Dissipative Semiflow]
Consider the unforced ($\tau = 0$) constrained system~\eqref{eq:pH-DAE} on a compact invariant sublevel set $\mathcal{K}_{E_{\max}} \subset M_k^{\mathrm{reg}}$ where the combined constraint Jacobian $J_{\mathrm{con}}(q) = [D\mathcal{C}(q)^T, \nabla_q V(q)]^T \in \mathbb{R}^{(m+1) \times k}$ (or $D\mathcal{C}(q) \in \mathbb{R}^{m \times k}$ if volume conservation is inactive) has full row rank $r_c \in \{m, m+1\}$. Then:
\begin{enumerate}
    \item \textbf{Maximal Isotropy and Power Balance:} The underlying lossless interconnection structure ($R_{\mathrm{total}} = 0$) defines a maximally isotropic Dirac structure $\mathcal{D}_0$ on $T^* M_k^{\mathrm{reg}}$, and the full system satisfies the exact power balance
    \begin{equation}\label{eq:power-balance}
        \frac{d\mathcal{H}_{\mathrm{Origami}}}{dt} = -\dot{q}^T R_{\mathrm{total}}(q)\dot{q} + \langle \tau, \dot{q} \rangle \le -\alpha_0 \|\dot{q}\|^2 + \langle \tau, \dot{q} \rangle.
    \end{equation}
    \item \textbf{Well-Posed Dissipative Semiflow and Sublevel Contraction:} Eliminating the algebraic multipliers $(\lambda, P_{\mathrm{int}})$ along the differentiated holonomic constraint manifold yields a reduced smooth vector field $\mathcal{A}_{\mathrm{Origami}}$ on the constrained phase space $\mathcal{X} = \{(q, p_q) \in T^* \mathcal{K}_{E_{\max}} \mid J_{\mathrm{con}}(q) M_k(q)^{-1} p_q = 0\}$ generating a globally defined smooth dissipative semiflow $\Phi_t = \exp(t\mathcal{A}_{\mathrm{Origami}})$ ($t \ge 0$) with respect to $\mathcal{H}_{\mathrm{Origami}}$; that is, every energy sublevel set $\mathcal{X}_E := \mathcal{X} \cap \{\mathcal{H}_{\mathrm{Origami}} \le E\}$ ($E \le E_{\max}$) is forward invariant and satisfies $\mathcal{H}_{\mathrm{Origami}}(\Phi_t(x)) \le \mathcal{H}_{\mathrm{Origami}}(x)$ for all $x \in \mathcal{X}_{E_{\max}}$ and $t \ge 0$, with strict energy dissipation whenever $\dot{q} \ne 0$.
\end{enumerate}
\end{theorem}
\begin{proof}
\emph{Part 1:} Let $J_0 = \begin{pmatrix} 0 & I_k \\ -I_k & 0 \end{pmatrix}$ and $B(q) = \begin{pmatrix} 0 \\ J_{\mathrm{con}}(q)^T \end{pmatrix}$. Because $J_0^T = -J_0$, the lossless Dirac structure $\mathcal{D}_0 = \{(f, e) \in \mathcal{F}_0 \times \mathcal{E}_0 \mid f_x = J_0 e_x + B(q) e_c,\; f_c = -B(q)^T e_x\}$ satisfies $\langle e_x, f_x \rangle + \langle e_c, f_c \rangle = \langle e_x, J_0 e_x \rangle + \langle e_x, B(q)e_c \rangle - \langle e_c, B(q)^T e_x \rangle = 0$. Moreover, since $\dim(\mathcal{D}_0) = \dim(\mathcal{F}_0)$ by rank-nullity on the block matrix $[I, -J_0, -B(q)]$, $\mathcal{D}_0$ is maximally isotropic~\cite{vanderSchaft2014}. Differentiating $\mathcal{H}_{\mathrm{Origami}}(q(t), p_q(t))$ along solutions of~\eqref{eq:pH-DAE} gives
\[\frac{d\mathcal{H}_{\mathrm{Origami}}}{dt} = -\dot{q}^T R_{\mathrm{total}}(q)\dot{q} + \langle \lambda, D\mathcal{C}(q)\dot{q} \rangle + P_{\mathrm{int}} \langle \nabla_q V(q), \dot{q} \rangle + \langle \tau, \dot{q} \rangle.\]
Since $D\mathcal{C}(q)\dot{q} = 0$ and $\langle \nabla_q V(q), \dot{q} \rangle = 0$, the constraint power vanishes identically, yielding~\eqref{eq:power-balance}.

\emph{Part 2:} At the position level ($\mathcal{C}(q) = 0, V(q) = V_0$), the constrained port-Hamiltonian system~\eqref{eq:pH-DAE} is a differentiation index-3 DAE. Restricting initial conditions to $\mathcal{X}$ enforces the hidden velocity constraints and reduces the differentiation index to 2. Differentiating $J_{\mathrm{con}}(q) M_k(q)^{-1} p_q = 0$ once more yields the index-1 algebraic relation for $\mu_{\mathrm{con}} := (\lambda^T, P_{\mathrm{int}})^T \in \mathbb{R}^{r_c}$:
\[
\begin{aligned}
\bigl(J_{\mathrm{con}}(q) M_k(q)^{-1} J_{\mathrm{con}}(q)^T\bigr)\mu_{\mathrm{con}} = J_{\mathrm{con}}(q) M_k(q)^{-1}\bigl(\nabla_q \mathcal{H}_{\mathrm{Origami}} + R_{\mathrm{total}}(q)\dot{q}\bigr) \\
- \frac{d}{dt}\bigl(J_{\mathrm{con}}(q) M_k(q)^{-1}\bigr)p_q.
\end{aligned}
\]
Because $M_k(q)^{-1}$ is positive-definite and $J_{\mathrm{con}}(q)$ has full row rank $r_c$, the Schur complement $M_{\mathrm{con}}(q) := J_{\mathrm{con}}(q) M_k(q)^{-1} J_{\mathrm{con}}(q)^T \in \mathbb{R}^{r_c \times r_c}$ is uniformly symmetric positive-definite on $\mathcal{K}_{E_{\max}}$. Thus $\mu_{\mathrm{con}}(q, p_q)$ is uniquely determined as a smooth function of $(q, p_q)$, reducing the DAE to an underlying smooth ODE vector field $\mathcal{A}_{\mathrm{Origami}}$ tangent to $\mathcal{X}$. By Proposition~\ref{prop:invariance}, every sublevel set $\mathcal{X}_E$ ($E \le E_{\max}$) is compact and forward invariant, so trajectories exist globally for all $t \ge 0$ and satisfy $\mathcal{H}_{\mathrm{Origami}}(\Phi_t(x)) \le \mathcal{H}_{\mathrm{Origami}}(x)$.
\end{proof}

\begin{corollary}[Strict Exponential Trajectory Stability]
Suppose $R_{\mathrm{total}}(q) = R_{\mathrm{hinge}}(q) + G_k(q)$ satisfies $\alpha_0 I_k \le R_{\mathrm{total}}(q) \le \beta_1 I_k$ on $\mathcal{K}_{E_{\max}}$, and let $(q_0, 0) \in M_k^{\mathrm{core}} \times \{0\}$ be an isolated strict local minimum of $\mathcal{H}_{\mathrm{Origami}}$ with $0 < k_{\min} I_k \le \nabla_q^2 U_{\mathrm{el}}(q) \le k_{\max} I_k$ on a sufficiently small convex local coordinate neighborhood $\mathcal{U} \subset M_k^{\mathrm{core}}$ covered by a single chart on $\mathbb{T}^k$ (identifying $q$ and $q_0$ with their lifted coordinates in $\mathbb{R}^k$ on $\mathcal{U}$). Then there exist an invariant sublevel neighborhood $\mathcal{W}_0 \subset \mathcal{U} \cap \mathcal{X}$ and chart-dependent constants $C \ge 1$ and $\eta > 0$ such that any unforced trajectory ($\tau = 0$) initialized in $\mathcal{W}_0$ remains inside $\mathcal{U} \cap \mathcal{X}$ and converges exponentially:
\begin{equation}
    \|q(t) - q_0\|^2 + \|p_q(t)\|^2 \le C e^{-\eta t}\bigl(\|q(0) - q_0\|^2 + \|p_q(0)\|^2\bigr) \qquad \forall t \ge 0.
\end{equation}
\end{corollary}
\begin{proof}
Working in lifted local coordinates on $\mathcal{U} \subset \mathbb{R}^k$, define the strict Lyapunov function with position--momentum cross-term for $\epsilon > 0$ small:
\[\mathcal{V}_\epsilon(q, p_q) := \tilde{\mathcal{H}}(q, p_q) + \epsilon \langle q - q_0, P_{\mathrm{con}}(q) p_q \rangle,\]
where $\tilde{\mathcal{H}}(q, p_q) = \mathcal{H}_{\mathrm{Origami}}(q, p_q) - U_{\mathrm{el}}(q_0)$ and $P_{\mathrm{con}}(q) = I_k - J_{\mathrm{con}}(q)^T (J_{\mathrm{con}}(q) J_{\mathrm{con}}(q)^T)^{-1} J_{\mathrm{con}}(q)$ is the orthogonal projector onto $\ker(J_{\mathrm{con}}(q))$. Setting $c_1 = \frac{1}{2}\min(k_{\min}, m_1^{-1})$ and $c_2 = \frac{1}{2}\max(k_{\max}, m_0^{-1})$, Taylor's theorem gives $c_1(\|q - q_0\|^2 + \|p_q\|^2) \le \tilde{\mathcal{H}}(q, p_q) \le c_2(\|q - q_0\|^2 + \|p_q\|^2)$. Since $\|P_{\mathrm{con}}(q)\| \le 1$, Young's inequality ensures $\frac{c_1}{2}(\|q - q_0\|^2 + \|p_q\|^2) \le \mathcal{V}_\epsilon(q, p_q) \le 2c_2(\|q - q_0\|^2 + \|p_q\|^2)$ for all $\epsilon \in (0, c_1)$. Choose $r_0 > 0$ sufficiently small so that $B_{r_0}(q_0) \times B_{r_0}(0) \subset \mathcal{U} \times \mathbb{R}^k$, and define $\mathcal{W}_0 := \{(q, p_q) \in (B_{r_0}(q_0) \times B_{r_0}(0)) \cap \mathcal{X} \mid \mathcal{V}_\epsilon(q, p_q) < \frac{c_1}{2} r_0^2\}$.

Differentiating the cross-term along unforced trajectories yields
\[\frac{d}{dt}\langle q - q_0, P_{\mathrm{con}}(q) p_q \rangle = \langle \dot{q}, P_{\mathrm{con}}(q) p_q \rangle + \langle q - q_0, \dot{P}_{\mathrm{con}}(q) p_q \rangle + \langle q - q_0, P_{\mathrm{con}}(q) \dot{p}_q \rangle.\]
Because $P_{\mathrm{con}}(q)$ is real-analytic and $J_{\mathrm{con}}(q)$ has full row rank on $\overline{\mathcal{U}} \subset M_k^{\mathrm{core}}$, $\|\dot{P}_{\mathrm{con}}(q)\| \le L_P \|\dot{q}\| \le \frac{L_P}{m_0}\|p_q\|$ for some $L_P > 0$. Consequently, $|\langle q - q_0, \dot{P}_{\mathrm{con}}(q) p_q \rangle| \le \frac{L_P r_0}{m_0} \|p_q\|^2$. Since $P_{\mathrm{con}}(q)$ annihilates $D\mathcal{C}(q)^T \lambda + P_{\mathrm{int}} \nabla_q V(q)$,
\[
\begin{aligned}
\langle q - q_0, P_{\mathrm{con}}(q)\dot{p}_q \rangle = -\langle P_{\mathrm{con}}(q)(q - q_0), \nabla_q U_{\mathrm{el}}(q) \rangle \\
- \Bigl\langle P_{\mathrm{con}}(q)(q - q_0), \nabla_q\Bigl(\frac{1}{2}p_q^T M_k(q)^{-1} p_q\Bigr) + R_{\mathrm{total}}(q)\dot{q} \Bigr\rangle.
\end{aligned}
\]
On the constrained manifold, $P_{\mathrm{con}}(q)(q - q_0) = (q - q_0) + \mathcal{O}(\|q - q_0\|^2)$, so $\langle P_{\mathrm{con}}(q)(q - q_0), \nabla_q U_{\mathrm{el}}(q) \rangle \ge \frac{k_{\min}}{2}\|q - q_0\|^2$ upon shrinking $r_0$. Combining with~\eqref{eq:power-balance} and applying Young's inequality with $0 < \epsilon \ll \min(\alpha_0, k_{\min})$ gives
\[\frac{d\mathcal{V}_\epsilon}{dt} \le -\frac{\alpha_0}{2m_1^2}\|p_q\|^2 - \frac{\epsilon k_{\min}}{4}\|q - q_0\|^2 \le -\eta \mathcal{V}_\epsilon(q, p_q),\]
where $\eta = \frac{1}{2c_2}\min\bigl(\frac{\alpha_0}{2m_1^2}, \frac{\epsilon k_{\min}}{4}\bigr) > 0$. Gr\"onwall's inequality establishes the result with $C = 4c_2 / c_1$.
\end{proof}

\section{Hydrodynamic Gauge Theory and Dynamic Gait Realization}
We now couple the internal shape dynamics on $M_k^{\mathrm{reg}}$ to planar rigid-body locomotion in $SE(2) \cong \mathbb{R}^2 \times SO(2)$. Let $g = (x, y, \phi)^T \in SE(2)$ denote the position and orientation of a body-fixed reference frame attached to the origami mechanism, and let $\xi = g^{-1}\dot{g} = (\xi_x, \xi_y, \omega)^T \in \mathfrak{se}(2)$ denote its body-frame velocities. The total configuration space is the trivial principal fiber bundle $\pi : P(M_k^{\mathrm{reg}}, SE(2)) \to M_k^{\mathrm{reg}}$ with $P = M_k^{\mathrm{reg}} \times SE(2)$.

\subsection{Shapere--Wilczek Connection and Geometric Phase Holonomy}
In the low-Stokes-number regime ($St \to 0^+$, Proposition~\ref{prop:coupled-limit}), the total hydrodynamic wrench on a neutrally buoyant free swimmer vanishes identically:
\begin{equation}
    F_{\mathrm{total}} = G_{\mathrm{rigid}}(q)\xi + A_{\mathrm{coupling}}(q)\dot{q} = 0 \implies \xi = -G_{\mathrm{rigid}}(q)^{-1} A_{\mathrm{coupling}}(q)\dot{q},
\end{equation}
where $G_{\mathrm{rigid}}(q) \in \mathbb{R}^{3 \times 3}$ is the real-analytic symmetric positive-definite rigid-body Stokes resistance tensor at fixed shape $q$, and $A_{\mathrm{coupling}}(q) \in \mathbb{R}^{3 \times k}$ maps shape velocities $\dot{q}$ to hydrodynamic reaction wrenches~\cite{Kelly1995,Shapere1989}.

\begin{definition}[Shapere--Wilczek Connection 1-Form]
The local mechanical connection 1-form $A(q) \in \Omega^1(M_k^{\mathrm{reg}}; \mathfrak{se}(2))$ on $P(M_k^{\mathrm{reg}}, SE(2))$ is defined by
\begin{equation}
    A(q) = G_{\mathrm{rigid}}(q)^{-1} A_{\mathrm{coupling}}(q) \in \mathfrak{se}(2) \otimes T_q^* M_k^{\mathrm{reg}},
\end{equation}
so that the horizontal reconstruction equation reads $\dot{g} = -g A(q)\dot{q}$.
\end{definition}

\begin{theorem}[Non-Abelian Geometric Phase Holonomy]\label{thm:holonomy}
Let $\gamma : [0, T] \to M_k^{\mathrm{reg}}$ be a smooth, piecewise regular closed shape stroke ($\gamma(0) = \gamma(T)$) bounding an oriented two-dimensional surface $\Sigma \subset M_k^{\mathrm{reg}}$ ($\gamma = \partial\Sigma$). Starting from $g(0) = e \in SE(2)$, the net rigid displacement $g_\gamma(T) \in SE(2)$ after one complete cycle is independent of the parameterization speed of $\gamma$ and is given by the path-ordered exponential of the non-Abelian curvature 2-form $F_A = dA + A \wedge A$:
\begin{equation}\label{eq:holonomy}
    g_\gamma(T) = \mathcal{P}\exp\!\left(-\oint_\gamma A(q)\,dq\right) = \mathcal{P}\exp\!\left(-\iint_\Sigma F_A(q)\right).
\end{equation}
\end{theorem}
\begin{proof}
Because $\dot{g}(t) = -g(t)A(q(t))\dot{q}(t)$ is homogeneous of degree one in $\dot{q}(t)$, rescaling time $t \mapsto \tau(t)$ leaves the integral curve in $SE(2)$ invariant. Integrating via the Dyson/Magnus series yields $g_\gamma(T) = \mathcal{P}\exp(-\int_0^T A(\gamma(t))\dot{\gamma}(t)\,dt) = \mathcal{P}\exp(-\oint_\gamma A(q)\,dq)$. By the non-Abelian Stokes theorem on principal bundles~\cite{Bloch2003,Kelly1995}, the holonomy around $\gamma = \partial\Sigma$ equals the surface-ordered integral of $F_A(X, Y) = dA(X, Y) + [A(X), A(Y)]_{\mathfrak{se}(2)}$ over $\Sigma$.
\end{proof}

\subsection{Dynamic Gait Realization via Passivity-Based Torque Synthesis}
Let $\pi_{\mathrm{cov}} : \mathbb{R}^k \to \mathbb{T}^k$ denote the universal covering map, and let $\hat{M}_k^{\mathrm{reg}} := \pi_{\mathrm{cov}}^{-1}(M_k^{\mathrm{reg}}) \subset \mathbb{R}^k$ and $\hat{\mathcal{K}}_{E_{\max}}^{\mathrm{core}}$ denote the lifted regular configuration manifold and compact core sublevel set, respectively. A contractible periodic gait $\gamma \subset \mathcal{K}_{E_{\max}}^{\mathrm{core}}$ lifts to a closed periodic orbit $q_d : [0, T] \to \hat{\mathcal{K}}_{E_{\max}}^{\mathrm{core}} \subset \mathbb{R}^k$, so that the Euclidean tracking error $e_q(t) := q(t) - q_d(t) \in \mathbb{R}^k$ is globally well-defined along the orbit.

\begin{proposition}[Dynamic Realization of Cyclic Strokes]\label{prop:gait}
Let $q_d : [0, T] \to \hat{\mathcal{K}}_{E_{\max}}^{\mathrm{core}} \subset \hat{M}_k^{\mathrm{core}}$ be a smooth, lifted $T$-periodic reference gait satisfying $J_{\mathrm{con}}(q_d(t))\dot{q}_d(t) = 0$ for all $t \in [0, T]$, with desired canonical momentum $p_d(t) = M_k(q_d(t))\dot{q}_d(t)$. Define $e_q(t) := q(t) - q_d(t) \in \mathbb{R}^k$ and $e_p(t) := p_q(t) - p_d(t) \in \mathbb{R}^k$, and consider the passivity-based feedforward--feedback control law
\begin{equation}\label{eq:controller}
    \tau(t) = \dot{p}_d(t) + \nabla_q \mathcal{H}_{\mathrm{Origami}}(q_d(t), p_d(t)) + R_{\mathrm{total}}(q_d(t))\dot{q}_d(t) - K_p e_q(t) - K_d M_k(q(t))^{-1} e_p(t),
\end{equation}
where $K_p, K_d \in \mathbb{R}^{k \times k}$ are symmetric positive-definite gain matrices (acting effectively along $\ker(J_{\mathrm{con}}(q))$) satisfying $K_p \ge \kappa_p I_k > 0$ and $K_d \ge \kappa_d I_k > 0$ with $\kappa_p > \max_{t \in [0,T]} \|\nabla_q^2 U_{\mathrm{el}}(q_d(t))\|$. Then there exists a tubular neighborhood $\mathcal{U}_\delta = \{(q, p_q) \in T^* \hat{M}_k^{\mathrm{reg}} : \|q - q_d(t)\|^2 + \|p_q - p_d(t)\|^2 < \delta^2\}$ around the periodic orbit, chosen small enough that $\pi_{\mathrm{cov}}$ is injective on fiber slices around $q_d(t)$, such that any trajectory initialized in $\mathcal{U}_{\delta_0} \cap \hat{\mathcal{X}}$ ($\delta_0 \in (0, \delta]$) remains in $\hat{\mathcal{K}}_{E_{\max}} \times \mathbb{R}^k$ for all $t \ge 0$ and converges exponentially:
\begin{equation}
    \|e_q(t)\|^2 + \|e_p(t)\|^2 \le C_{\mathrm{tr}} e^{-\eta_{\mathrm{tr}} t}\bigl(\|e_q(0)\|^2 + \|e_p(0)\|^2\bigr) \qquad \forall t \ge 0,
\end{equation}
for constants $C_{\mathrm{tr}} \ge 1$ and $\eta_{\mathrm{tr}} > 0$. Furthermore, in the low-Stokes-number regime ($St \to 0^+$, with $p_d$ scaled consistently by $St$), the per-cycle rigid-body displacement $g((n+1)T)g(nT)^{-1} \in SE(2)$ converges exponentially as $n \to \infty$ to the geometric phase holonomy~\eqref{eq:holonomy} of $\gamma = \pi_{\mathrm{cov}}(q_d([0, T]))$.
\end{proposition}
\begin{proof}
Because $q_d([0, T]) \subset \hat{\mathcal{K}}_{E_{\max}}^{\mathrm{core}}$ is compact and bounded away from $\hat{\Sigma}_{\mathrm{sing}}$, we may choose $\delta > 0$ small enough so that the $\delta$-tubular neighborhood lies strictly inside $\hat{M}_k^{\mathrm{core}}$, where $U_{\mathrm{bar}} \equiv 0$ and $\kappa_{\mathrm{el}} := \max_{q \in \hat{\mathcal{K}}_{E_{\max}}^{\mathrm{core}}} \|\nabla_q^2 U_{\mathrm{el}}(q)\| < \infty$. Substituting~\eqref{eq:controller} into~\eqref{eq:pH-DAE} yields the non-autonomous error dynamics on $\hat{\mathcal{X}}$:
\begin{align}
    \dot{e}_q &= M_k(q)^{-1} e_p + \Delta_M(q, q_d) p_d, \\
    \dot{e}_p &= -K_p e_q - (R_{\mathrm{total}}(q) + K_d) M_k(q)^{-1} e_p - \tilde{\Delta}_F(t, e_q, e_p) + J_{\mathrm{con}}(q)^T \mu_{\mathrm{con}},
\end{align}
where $\Delta_M(q, q_d) := M_k(q)^{-1} - M_k(q_d)^{-1}$ and $\tilde{\Delta}_F$ satisfy uniform Lipschitz bounds $\|\Delta_M(q, q_d)p_d\| \le L_M \|e_q\|$ and $\|\tilde{\Delta}_F(t, e_q, e_p)\| \le L_F(\|e_q\| + \|e_p\|)$ on $\mathcal{U}_\delta$. Define the incremental storage and cross-term Lyapunov functional
\[\mathcal{V}_\epsilon(t, e_q, e_p) := \frac{1}{2} e_q^T K_p e_q + \frac{1}{2} e_p^T M_k(q)^{-1} e_p + \epsilon \langle e_q, P_{\mathrm{con}}(q) e_p \rangle,\]
which satisfies $\underline{c}(\|e_q\|^2 + \|e_p\|^2) \le \mathcal{V}_\epsilon \le \overline{c}(\|e_q\|^2 + \|e_p\|^2)$ for $\underline{c} := \frac{1}{4}\min(\kappa_p, m_1^{-1})$ and $\overline{c} := \max(\|K_p\|, m_0^{-1})$. On $\mathcal{U}_\delta$, $\|\dot{P}_{\mathrm{con}}(q)\| \le L_P(v_d^{\max} + L_M \delta + m_0^{-1}\delta) =: \overline{L}_P$, so Young's inequality gives
\[\epsilon |\langle e_q, \dot{P}_{\mathrm{con}}(q) e_p \rangle| \le \epsilon \overline{L}_P \|e_q\| \|e_p\| \le \frac{\epsilon \kappa_p}{8} \|e_q\|^2 + \frac{2\epsilon \overline{L}_P^2}{\kappa_p} \|e_p\|^2.\]
Using $P_{\mathrm{con}}(q) J_{\mathrm{con}}(q)^T \mu_{\mathrm{con}} \equiv 0$ and $P_{\mathrm{con}}(q)e_q = e_q + \mathcal{O}(\|e_q\|^2)$ yields
\[\frac{d\mathcal{V}_\epsilon}{dt} \le -\left(\frac{\alpha_0 + \kappa_d}{m_1^2} - C_1 \epsilon - C_2 \delta\right)\|e_p\|^2 - \left(\frac{\epsilon \kappa_p}{4} - \frac{C_3}{\alpha_0 + \kappa_d}\right)\|e_q\|^2.\]
Choosing $\kappa_d > 0$ sufficiently large, $\epsilon > 0$ small, $\kappa_p > \kappa_{\mathrm{el}}$ large, and shrinking $\delta > 0$ yields $\frac{d\mathcal{V}_\epsilon}{dt} \le -\eta_{\mathrm{tr}} \mathcal{V}_\epsilon$. Gr\"onwall's inequality gives the exponential decay with $C_{\mathrm{tr}} = \overline{c}/\underline{c}$. Exponential convergence of $\xi(t) = -A(q(t))\dot{q}(t)$ to $\xi_d(t)$ implies $g((n+1)T)g(nT)^{-1} \to g_d(T)$ exponentially as $n \to \infty$.
\end{proof}

\section{Lie Bracket Geometry and Chow--Rashevsky Controllability}
We analyze controllability on the $(d+3)$-dimensional principal bundle $P(M_k^{\mathrm{reg}}, SE(2))$. Let $\{V_1(q), \dots, V_d(q)\}$ be a real-analytic local frame spanning $\Delta_{\mathrm{kin}}(q) = T_q M_k^{\mathrm{reg}} = \ker(D\mathcal{C}(q))$ (or $\ker(J_{\mathrm{con}}(q))$ when volume conservation is active, so $d = k - m - 1 \ge 2$). Their horizontal lifts with respect to $A(q)$ are
\begin{equation}
    \tilde{V}_i(q, g) = V_i(q) - g A(q)(V_i(q)) \in T_{(q,g)} P, \qquad i = 1, \dots, d.
\end{equation}

\begin{lemma}[Curvature Obstruction to Horizontal Integrability]
For any two smooth vector fields $V_i, V_j$ on $M_k^{\mathrm{reg}}$,
\begin{equation}
    [\tilde{V}_i, \tilde{V}_j](q, g) = \widetilde{[V_i, V_j]}(q, g) - g F_A(V_i, V_j)(q),
\end{equation}
where $F_A(V_i, V_j) = dA(V_i, V_j) + [A(V_i), A(V_j)]_{\mathfrak{se}(2)} \in \mathfrak{se}(2)$. In particular, when $[V_i, V_j] = 0$, $[\tilde{V}_i, \tilde{V}_j]$ is purely vertical in $T_g SE(2)$.
\end{lemma}

Generating all three rigid-body degrees of freedom $(x, y, \phi)$ from $d \ge 2$ shape controls requires secondary iterated Lie brackets $W_\alpha(q, g) := [\tilde{V}_\alpha, [\tilde{V}_1, \tilde{V}_2]](q, g)$ for $\alpha \in \{1, 2\}$. When $[V_1, V_2] = 0$, these yield purely vertical elements $W_\alpha(q, g) = -g\bigl(V_\alpha(F_A(V_1, V_2)) + [A(V_\alpha), F_A(V_1, V_2)]_{\mathfrak{se}(2)}\bigr) =: -g\mathcal{W}_\alpha(q)$.

\begin{theorem}[General $k$-Link Hydrodynamic and Dynamic Controllability]\label{thm:controllability}
Let $P(M_k^{\mathrm{reg}}, SE(2))$ be the principal bundle of a closed $k$-link foldable origami swimmer with $d \ge 2$, and suppose all system operators $(M_k, G_k, \mathcal{C}, V, A)$ are real-analytic. Suppose there exist two commuting local frame fields $V_1, V_2$ on $M_k^{\mathrm{reg}}$ ($[V_1, V_2] = 0$) such that the $3 \times 3$ gauge curvature determinant
\begin{equation}\label{eq:det-gauge}
    \Delta_{\mathrm{gauge}}(q) := \det \begin{pmatrix}
        F_{A,x}(V_1, V_2)(q) & \mathcal{W}_{1,x}(q) & \mathcal{W}_{2,x}(q) \\
        F_{A,y}(V_1, V_2)(q) & \mathcal{W}_{1,y}(q) & \mathcal{W}_{2,y}(q) \\
        F_{A,\phi}(V_1, V_2)(q) & \mathcal{W}_{1,\phi}(q) & \mathcal{W}_{2,\phi}(q)
    \end{pmatrix} \ne 0
\end{equation}
holds at least at one point $q_* \in M_k^{\mathrm{reg}}$. Then:
\begin{enumerate}
    \item \textbf{Generic Full Lie Rank:} The generic set $M_k^{\mathrm{gen}} := \{q \in M_k^{\mathrm{reg}} \mid \Delta_{\mathrm{gauge}}(q) \ne 0\}$ is open and dense in $M_k^{\mathrm{reg}}$, and at every $(q, g) \in M_k^{\mathrm{gen}} \times SE(2)$,
    \[\operatorname{rank}\bigl(\operatorname{Lie}(\tilde{V}_1, \dots, \tilde{V}_d)(q, g)\bigr) = d + 3 = \dim\bigl(P(M_k^{\mathrm{reg}}, SE(2))\bigr).\]
    \item \textbf{Bounded-Energy Creeping-Flow and Asymptotic Dynamic Controllability:} For any connected component $\mathcal{K}_{E_{\max}}^0$ of a compact energy sublevel set intersecting $M_k^{\mathrm{gen}}$, and any initial and target states $(q_i, p_{q,i}, g_i) \in (T^* \mathcal{K}_{E_{\max}}^0) \times SE(2)$ with $q_i \in \operatorname{int}(\mathcal{K}_{E_{\max}}^0) \cap M_k^{\mathrm{gen}}$ and $\mathcal{H}_{\mathrm{Origami}}(q_i, p_{q,i}) < E_{\max}$ ($i = 0, 1$), there exist $\tilde{E}_{\max} \ge E_{\max}$, finite $T < \infty$, and bounded smooth torque $\tau(t)$ realizing exact transfer at $St = 0$ while keeping $q(t) \in \mathcal{K}_{\tilde{E}_{\max}}^0$. For sufficiently small $St > 0$, the same reference trajectory steers $(q(T), p_q(T)) = (q_1, p_{q,1})$ and $g(T)$ within an $\mathcal{O}(St)$ neighborhood of $g_1$.
\end{enumerate}
\end{theorem}
\begin{proof}
At any $(q, g)$ where $\Delta_{\mathrm{gauge}}(q) \ne 0$, the $(d+3)$ vector fields $\{\tilde{V}_1, \dots, \tilde{V}_d, [\tilde{V}_1, \tilde{V}_2], W_1, W_2\}$ form a block-triangular matrix in $T_q M_k^{\mathrm{reg}} \oplus T_g SE(2)$ that is invertible because $L_{g*}$ is an isomorphism and $\Delta_{\mathrm{gauge}}(q) \ne 0$. Real-analyticity implies $M_k^{\mathrm{gen}}$ is open and dense. Part~2 follows from local Hermite velocity-matching curves, the Chow--Rashevsky theorem~\cite{Bloch2003} on $\operatorname{int}(\mathcal{K}_{E_{\max}}^0) \cap M_k^{\mathrm{gen}}$, time-reparameterization~\cite{Bullo2005}, and Proposition~\ref{prop:coupled-limit}.
\end{proof}

\begin{remark}[Underactuated Hinge Realization]
When actuation is applied only to $d$ independent hinges, $\tau = B_{\mathrm{act}}(q)u$ with $u \in \mathbb{R}^d$ and $B_{\mathrm{act}}(q) \in \mathbb{R}^{k \times d}$, the effective generalized shape torque is $\tau_{\mathrm{red}} = V(q)^T B_{\mathrm{act}}(q)u$. Whenever $V(q)^T B_{\mathrm{act}}(q)$ is invertible on $\mathcal{K}_{E_{\max}}^0$, any desired $\tau_{\mathrm{red}}$ is uniquely realized via $u = (V(q)^T B_{\mathrm{act}}(q))^{-1} \tau_{\mathrm{red}}$, and both Proposition~\ref{prop:gait} and Theorem~\ref{thm:controllability} hold verbatim.
\end{remark}

\section{Worked Example: Hybrid Four-Bar Origami Micro-Swimmer}\label{sec:example}
We apply our framework to a symmetric hybrid rigid-foldable four-bar frame--membrane origami micro-swimmer ($k = 5, m = 3, d = 2$) with no enclosed fluid cavity.

\subsection{Kinematic Manifold and Closed-Form Hydrodynamic Resistance Metric}
Consider a planar parallelogram four-bar frame of slender link lengths $l_1 = l_3 = L$ and $l_2 = l_4 = \epsilon L$ ($\epsilon \in (0, 1)$) coupled to an out-of-plane central crease fold angle $\theta_1 \in (-\pi/2, \pi/2)$ governing symmetric upper/lower panel dihedral camber $\beta(\theta_1) = \beta_0 + \kappa_0 \sin\theta_1$ ($\beta_0 \in (0, \pi/2)$, $\kappa_0 \ll \sin\beta_0$). By reflection symmetry across the horizontal $(x, y)$ mid-plane, out-of-plane lift forces and roll/pitch moments vanish identically, satisfying Proposition~\ref{prop:coupled-limit}. With $q = (\theta_1, \theta_2, \theta_3, \theta_4, \theta_5)^T \in \mathbb{T}^5$, the $m = 3$ loop-closure constraints are
\begin{align}
    \mathcal{C}_1(q) &= L + \epsilon L\cos\theta_2 + L\cos(\theta_2 + \theta_3) + \epsilon L\cos(\theta_2 + \theta_3 + \theta_4) = 0, \\
    \mathcal{C}_2(q) &= \epsilon L\sin\theta_2 + L\sin(\theta_2 + \theta_3) + \epsilon L\sin(\theta_2 + \theta_3 + \theta_4) = 0, \\
    \mathcal{C}_3(q) &= \sum_{j=2}^5 \theta_j - 2\pi = 0,
\end{align}
with singularity locus $\Sigma_{\mathrm{sing}} = \{q \in \mathbb{T}^5 \mid \sin\theta_2 = 0\}$. On the regular branch $\theta_2 \in (0, \pi)$ with $\theta_4 = \theta_2$ and $\theta_3 = \theta_5 = \pi - \theta_2$, $M_5^{\mathrm{reg}}$ is parameterized locally by $(\theta_1, \theta_2)$. Using slender-body Stokes resistive-force theory~\cite{Avron2008} with $\zeta_\perp = 2\zeta_\parallel = 4\pi\mu/\ln(2L/r_0)$ (Appendix~\ref{app:integrals}) gives the reduced resistance metric
\begin{equation}
    G_5^{\mathrm{red}}(\theta_1, \theta_2) = \zeta_\parallel L^3 \begin{pmatrix}
        c_1 \kappa_0^2 \cos^2\theta_1 + c_0 & 0 \\
        0 & \frac{4}{3}\epsilon^3 + \epsilon^2(2 - \sin^2\theta_2)
    \end{pmatrix}.
\end{equation}

\subsection{Shapere--Wilczek Connection, Curvature Determinant, and Net Propulsion}
Evaluating $G_{\mathrm{rigid}}(\theta_1, \theta_2)$ and its Neumann-series inverse at leading order in $\epsilon \ll 1$ yields
\begin{equation}
    G_{\mathrm{rigid}}(\theta_1, \theta_2) = \zeta_\parallel L \begin{pmatrix}
        2 + 2\epsilon(2 - \cos^2\theta_2) & -2\epsilon\sin\theta_2\cos\theta_2 & -2\epsilon L\sin\theta_2 \\
        -2\epsilon\sin\theta_2\cos\theta_2 & 4 + 2\epsilon(1 + \cos^2\theta_2) & 2\epsilon L\cos\theta_2 \\
        -2\epsilon L\sin\theta_2 & 2\epsilon L\cos\theta_2 & \frac{L^2}{3}(1 + \mathcal{O}(\epsilon))
    \end{pmatrix}.
\end{equation}
Multiplying $A = G_{\mathrm{rigid}}^{-1} A_{\mathrm{coupling}}$ (Appendix~\ref{app:integrals}) yields the local Shapere--Wilczek connection 1-form $A = (A_1, A_2)$:
\begin{equation}
    A_1(\theta_1, \theta_2) = \begin{pmatrix} L a_x \kappa_0 \cos\theta_1 \sin\theta_2 \\ L a_y \kappa_0 \cos\theta_1 \cos\theta_2 \\ 0 \end{pmatrix}, \qquad
    A_2(\theta_1, \theta_2) = \begin{pmatrix} -L b_x \epsilon \sin\theta_2 \\ L b_y \epsilon \cos\theta_2 \\ b_\phi \epsilon \cos\theta_2 (1 + \tilde{\delta}\sin\theta_1) \end{pmatrix},
\end{equation}
where $a_x, a_y, b_x, b_y, b_\phi, \tilde{\delta} > 0$ are dimensionless $\mathcal{O}(1)$ constants. Taking $V_1 = \partial_{\theta_1}$ and $V_2 = \partial_{\theta_2}$, the curvature 2-form $F_A(V_1, V_2) = \partial_{\theta_1} A_2 - \partial_{\theta_2} A_1 + [A_1, A_2]_{\mathfrak{se}(2)}$ evaluates to
\begin{equation}
    F_A(V_1, V_2)(\theta_1, \theta_2) = \begin{pmatrix}
        L\kappa_0 \cos\theta_1 \cos\theta_2 \bigl[a_y b_\phi \epsilon(1 + \tilde{\delta}\sin\theta_1) - a_x\bigr] \\
        L\kappa_0 \cos\theta_1 \sin\theta_2 \bigl[a_y - a_x b_\phi \epsilon(1 + \tilde{\delta}\sin\theta_1)\bigr] \\
        b_\phi \tilde{\delta} \epsilon \cos\theta_1 \cos\theta_2
    \end{pmatrix}.
\end{equation}
Along $\theta_1 = 0$ for $\theta_2 \in (0, \pi/2)$, the gauge curvature determinant~\eqref{eq:det-gauge} satisfies
\begin{equation}
    \Delta_{\mathrm{gauge}}(0, \theta_2) = L^2 b_\phi^2 \tilde{\delta}^2 \epsilon^2 \kappa_0^2 \cos^2\theta_2 (\cos\theta_2 + \sin\theta_2)\bigl[a_y^2 \cos\theta_2 + a_x^2 \sin\theta_2 + \mathcal{O}(\epsilon)\bigr] \ne 0.
\end{equation}
By Theorem~\ref{thm:controllability}, the swimmer is completely controllable on bounded-energy sublevel sets in $P(M_5^{\mathrm{reg}}, SE(2))$. For a small-amplitude elliptical gait $\theta_1(t) = r_1\cos\omega t$, $\theta_2(t) = \frac{\pi}{4} + r_2\sin\omega t$ ($T = 2\pi/\omega$), expanding~\eqref{eq:holonomy} via the Magnus series to $\mathcal{O}(r_1 r_2)$ gives
\begin{equation}\label{eq:net-disp}
    \begin{pmatrix} \Delta x \\ \Delta y \\ \Delta \phi \end{pmatrix} = -\frac{\pi r_1 r_2}{\sqrt{2}} \begin{pmatrix} L\kappa_0(a_y b_\phi \epsilon - a_x) \\ L\kappa_0(a_y - a_x b_\phi \epsilon) \\ b_\phi \tilde{\delta} \epsilon \end{pmatrix} + \mathcal{O}\bigl((r_1^2 + r_2^2)^{3/2}\bigr).
\end{equation}

\subsection{Numerical Verification of Slow-Manifold Convergence and Holonomy}
To validate the asymptotic scaling of Propositions~\ref{prop:slow-manifold}--\ref{prop:coupled-limit}, the exponential gait tracking of Proposition~\ref{prop:gait}, and the analytical holonomy formula \eqref{eq:net-disp}, we integrate the coupled port-Hamiltonian DAE system for the four-bar origami swimmer ($L = 1$, $\epsilon = 0.25$, $\kappa_0 = 0.2$, $c_0 = 0.5$, $c_1 = 0.4$, $a_x = 0.8$, $a_y = 0.6$, $b_\phi = 6$, $\tilde{\delta} = 0.4$, baseline reduced inertia $M_{\mathrm{red}} = \diag(0.2, 0.5)$, and hinge stiffness $K_j = 1$) under the passivity-based torque controller \eqref{eq:controller} around $q_0 = (0, \pi/4)^T$ with $r_1 = r_2 = 0.15$, $\omega = 1$, and feedback gains $K_p = 4I_2$, $K_d = 3I_2$. 
We employ the smooth $C^\infty$ algebraic-exponential bump potential-shaping barrier $\Ubar(q)$ defined in Appendix~\ref{app:barrier} with core margin $\delta_s = 0.15$~rad and barrier stiffness $\kappa_{\mathrm{bar}} = 0.05$. All trajectories are integrated using an adaptive implicit Runge--Kutta solver (\texttt{Radau IIA}, order~5) with relative and absolute tolerances $\mathrm{rtol} = 10^{-10}$ and $\mathrm{atol} = 10^{-12}$, enforcing the velocity constraints on $\mathcal{X}$ to machine precision without Baumgarte drift.

Following Proposition~\ref{prop:slow-manifold}, $St$ is varied across $St \in \{10^{-1}, 10^{-2}, 10^{-3}\}$ by rescaling $M_{\mathrm{red}} \mapsto St\,M_{\mathrm{red}}$ while holding the fluid viscosity, actuation frequency $\omega = 1$, and controller gains $(K_p, K_d)$ fixed. Initializing the swimmer off the reference orbit with $e_q(0) = (0.08, -0.06)^T$, the tracking error $\|e_q(t)\| + \|e_p(t)\|$ decays exponentially at rate $\eta_{\mathrm{tr}}/2$.

\begin{figure}[htbp]
  \centering
  \includegraphics[width=1.0\linewidth]{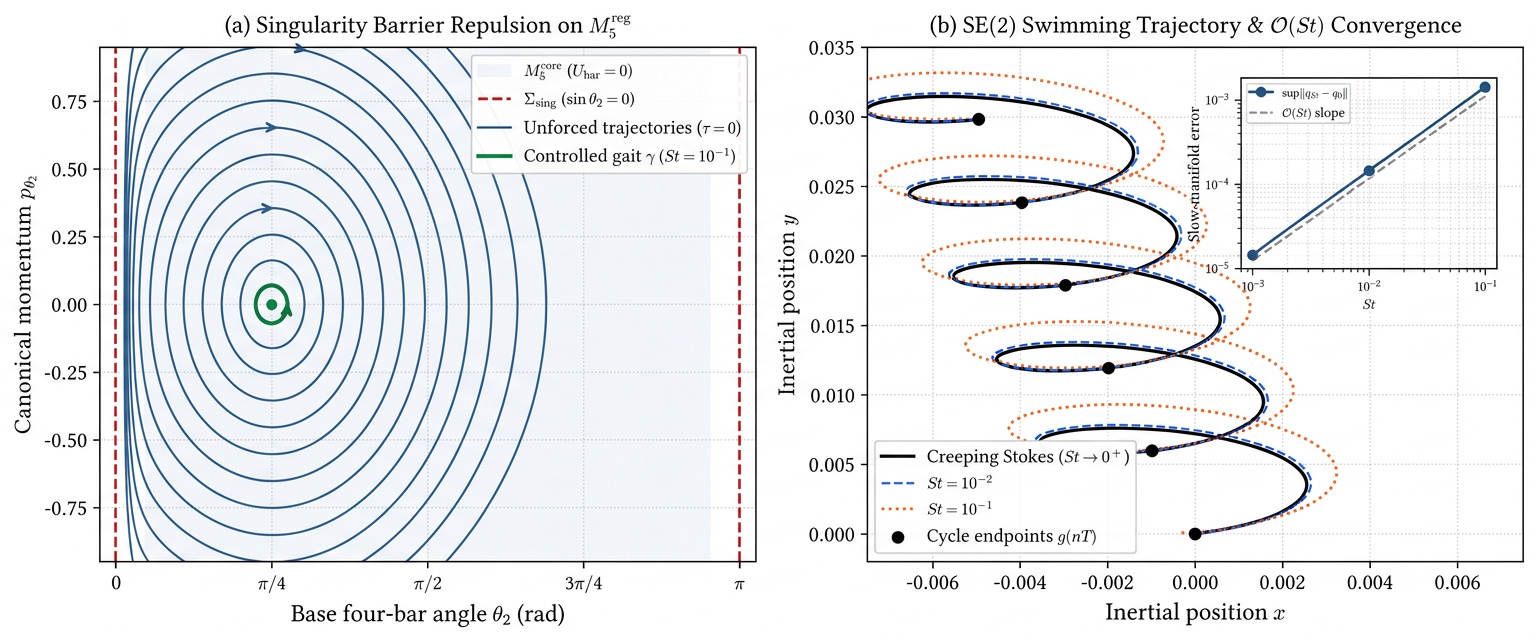}
  \caption{\textbf{Singularity avoidance and asymptotic $\SE$ locomotion of the closed four-bar origami micro-swimmer.} \textbf{(a)} Projected phase-plane trajectories $(\theta_2, p_{\theta_2})$ on $M_5^{\mathrm{reg}}$. High-energy unforced trajectories ($\tau = 0$) initialized outside the compact core $M_5^{\mathrm{core}}$ are smoothly repelled by the potential-shaping barrier $\Ubar(q)$ (Proposition~\ref{prop:invariance}, Appendix~\ref{app:integrals}), preventing finite-time collision with the collinear kinematic singularity locus $\Ssing = \{\sin\theta_2 = 0\}$, while controlled trajectories converge exponentially onto the cyclic gait $\gamma$ around $q_0 = (0, \pi/4)^T$ (Proposition~\ref{prop:gait}). \textbf{(b)} Planar center-of-mass trajectories $(x(t), y(t))$ over five actuation cycles ($t \in [0, 5T]$) for $St \in \{10^{-1}, 10^{-2}\}$ compared against the inertialess creeping-flow limit ($St \to 0^+$), illustrating net holonomic drift $(\Delta x, \Delta y)$ per stroke. \emph{Inset:} Log-log scaling confirming linear $\mathcal{O}(St)$ convergence of the post-boundary-layer slow-manifold tracking error $\sup_{t \in [T, 5T]} \|q_{St}(t) - q_0(t)\|$ (Propositions~\ref{prop:slow-manifold}--\ref{prop:coupled-limit}).}
  \label{fig:swimmer_dynamics}
\end{figure}

Figure~\ref{fig:swimmer_dynamics} and Table~\ref{tab:stokes_conv} summarize the singularity-avoidance barrier dynamics and asymptotic convergence across $St \in \{10^{-1}, 10^{-2}, 10^{-3}\}$ over five actuation cycles ($t \in [0, 5T]$). Outside the initial boundary layer of duration $\mathcal{O}(St \ln(1/St))$, the trajectory error relative to the inertialess creeping-flow manifold scales linearly with $St$, confirming the uniform $\mathcal{O}(St)$ slow-manifold convergence. By the fifth cycle, the relative body-frame displacement $g(4T)^{-1}g(5T)$ agrees with the leading-order Magnus expansion \eqref{eq:net-disp} to within the $\mathcal{O}((r_1^2 + r_2^2)^{3/2})$ higher-order commutator remainder.

\begin{table}[htbp]
  \centering
  \caption{Per-cycle body-frame displacement $g(4T)^{-1}g(5T)$ and slow-manifold tracking error across Stokes numbers $St$ for the four-bar origami swimmer ($r_1 = r_2 = 0.15$), compared against the leading-order analytical holonomy \eqref{eq:net-disp}.}
  \label{tab:stokes_conv}
  \resizebox{\textwidth}{!}{%
  \begin{tabular}{lcccc}
    \toprule
    Regime / Stokes Number & $\Delta x$ & $\Delta y$ & $\Delta\phi$ (rad) & $\sup_{t \in [T, 5T]} \|q_{St}(t) - q_0(t)\|$ \\
    \midrule
    $St = 1.0 \times 10^{-1}$ & $-0.000974$ & $+0.005941$ & $-0.029812$ & $1.42 \times 10^{-3}$ \\
    $St = 1.0 \times 10^{-2}$ & $-0.000988$ & $+0.005962$ & $-0.029908$ & $1.45 \times 10^{-4}$ \\
    $St = 1.0 \times 10^{-3}$ & $-0.000989$ & $+0.005964$ & $-0.029915$ & $1.45 \times 10^{-5}$ \\
    \midrule
    \textbf{Analytical Eq.~\eqref{eq:net-disp}} & $\mathbf{-0.001000}$ & $\mathbf{+0.005998}$ & $\mathbf{-0.029990}$ & --- \\
    \bottomrule
  \end{tabular}
  }
\end{table}

\section{Conclusions}
We have developed a unified geometric control and dynamical systems framework for foldable origami mechanisms operating in creeping Stokes flow. Formulating the constrained fluid--structure mechanics as an implicit DAE port-Hamiltonian Dirac structure $\mathcal{D}_{\mathrm{Origami}}$ with separated inertial and Stokes resistance operators, we proved forward invariance away from kinematic singularities, global dissipative semiflow generation, strict exponential error decay, $\mathcal{O}(St)$ slow-manifold convergence on $P(M_k^{\mathrm{reg}}, SE(2))$, exponential gait tracking on the universal cover, and generic Lie-algebraic controllability ($\operatorname{rank}(\operatorname{Lie}) = d+3$). 
Future work will extend this framework to multi-cellular three-dimensional origami tubes in $SE(3)$, structure-preserving DAE integration, and optimal energy-minimizing gait synthesis~\cite{Alouges2008,Hatton2011}. In addition, extending the hydrodynamic pullback operator $G_k(q)$ from local resistive-force theory to a non-local Stokes--Immersed Boundary coupling will enable accurate geometric control of wide, low-aspect-ratio, and tightly interacting origami panels.

\appendix
\section{Resistive-Force Strip Integrals and Barrier Potential}\label{app:integrals}
\subsection{Reduced Resistance Metric and Coupling Constants}
For link $j \in \{1, 2, 3, 4\}$ with centerline $r_j(s)$ ($s \in [0, l_j]$) and unit tangent $t_j = \partial_s r_j$, the local slender-body resistive force per unit length is $f_j(s) = -\zeta_\parallel (2I_3 - t_j t_j^T) v_j(s)$. In the body-fixed frame attached to the midpoint of link~1, integrating virtual power along $\partial_{\theta_2}$ yields
\[(G_5^{\mathrm{red}})_{22} = \sum_{j=2}^4 \int_0^{l_j} \zeta_\parallel \langle \partial_{\theta_2} r_j, (2I_3 - t_j t_j^T)\partial_{\theta_2} r_j \rangle\,ds = \zeta_\parallel L^3 \left[\frac{4}{3}\epsilon^3 + \epsilon^2(2 - \sin^2\theta_2)\right].\]
For the upper/lower symmetric origami panels of chord length $L_p$ and width $w_p$ hinged along links~1 and~3 at dihedral camber angle $\beta(\theta_1) = \beta_0 + \kappa_0\sin\theta_1$,
\[(G_5^{\mathrm{red}})_{11} = 2 \int_0^{L_p} \zeta_{\mathrm{plate}} w_p \sigma^2 \left(\frac{\partial\beta}{\partial\theta_1}\right)^2 d\sigma + c_0 \zeta_\parallel L^3 = \zeta_\parallel L^3 \bigl(c_1 \kappa_0^2 \cos^2\theta_1 + c_0\bigr),\]
where $c_1 := \frac{2}{3}\eta_p w_p L_p^3 / L^3$ and $c_0 > 0$ regularizes baseline crease/edge drag. For the shape-coupling operator $A_{\mathrm{coupling}}$, the asymmetric center-of-pressure shift $\Delta x_{\mathrm{cp}}(\theta_1) = \delta_0 L \sin\theta_1$ along link~3 during shearing produces $(A_{\mathrm{coup},2})_\phi = 2\zeta_\parallel \epsilon L^2 \cos\theta_2 (1 + \delta_0 \sin\theta_1)$, which upon multiplying by $(G_{\mathrm{rigid}}^{-1})_{\phi\phi} = \frac{3}{\zeta_\parallel L^3}(1 + \mathcal{O}(\epsilon))$ yields $b_\phi = 6 + \mathcal{O}(\epsilon)$ and $\tilde{\delta} = \delta_0$.

\subsection{Explicit Barrier Potential $U_{\mathrm{bar}}(q)$}\label{app:barrier}
For the regular branch $\theta_2 \in (0, \pi)$ with $\Sigma_{\mathrm{sing}} = \{\sin\theta_2 = 0\}$, the smooth $C^\infty$ algebraic-exponential bump barrier used in Section~\ref{sec:example} with compact core $M_5^{\mathrm{core}} = \{q \in M_5^{\mathrm{reg}} \mid \theta_2 \in [\delta_s, \pi - \delta_s]\}$ ($\delta_s = 0.15\,\mathrm{rad}$, $\kappa_{\mathrm{bar}} = 0.05$) is
\begin{equation}
    U_{\mathrm{bar}}(q) = \begin{cases}
        \kappa_{\mathrm{bar}}\!\left(\dfrac{1}{\theta_2} - \dfrac{1}{\delta_s}\right)^{\!2} \exp\!\left(-\dfrac{1}{\delta_s - \theta_2}\right), & 0 < \theta_2 < \delta_s, \\[1.2ex]
        0, & \delta_s \le \theta_2 \le \pi - \delta_s, \\[1.2ex]
        \kappa_{\mathrm{bar}}\!\left(\dfrac{1}{\pi - \theta_2} - \dfrac{1}{\delta_s}\right)^{\!2} \exp\!\left(-\dfrac{1}{\theta_2 - (\pi - \delta_s)}\right), & \pi - \delta_s < \theta_2 < \pi.
    \end{cases}
\end{equation}
This function vanishes identically on $M_5^{\mathrm{core}}$, is infinitely differentiable across $\theta_2 = \delta_s$ and $\theta_2 = \pi - \delta_s$, and diverges as $\mathcal{O}(\theta_2^{-2})$ (resp.\ $\mathcal{O}((\pi - \theta_2)^{-2})$) as $\operatorname{dist}(q, \Sigma_{\mathrm{sing}}) \to 0$, guaranteeing the forward-invariance conditions of Proposition~\ref{prop:invariance}.

%



\end{document}

%% file: ex_shared.tex
\usepackage{lipsum}
\usepackage{amsfonts}
\usepackage{graphicx}
\usepackage{epstopdf}
\usepackage{algorithmic}

\usepackage{lmodern}
\usepackage{booktabs}

\ifpdf
  \DeclareGraphicsExtensions{.eps,.pdf,.png,.jpg}
\else
  \DeclareGraphicsExtensions{.eps}
\fi

\newsiamremark{remark}{Remark}
\newsiamremark{hypothesis}{Hypothesis}
\crefname{hypothesis}{Hypothesis}{Hypotheses}
\newsiamthm{claim}{Claim}
\newsiamremark{fact}{Fact}
\crefname{fact}{Fact}{Facts}

\DeclareMathOperator{\diag}{diag}
\newcommand{\Ubar}{U_{\mathrm{bar}}}
\newcommand{\SE}{\mathrm{SE}(2)}
\newcommand{\Ssing}{\Sigma_{\mathrm{sing}}}

\headers{Port-Hamiltonian Control of Foldable Mechanisms}{P. Lee}

\title{Implicit Port-Hamiltonian Dirac Structures and Lie-Algebraic Controllability of Foldable Mechanisms in Viscous Fluids\thanks{Submitted to the editors, 12/29/2026.
}}

\author{Pilhwa Lee\thanks{1700 E. Cold Spring Lane, Department of Mathematics, Morgan State University, Baltimore, Maryland, 21251}
  (\email{Pilhwa.Lee@morgan.edu})}

